\documentclass[11pt,a4paper,reqno]{amsart}
\usepackage[utf8]{inputenc}
\usepackage[T1]{fontenc}
\usepackage{amsmath,amssymb,amsthm,mathrsfs}
\usepackage[margin=1in]{geometry}
\usepackage[colorlinks=true,linkcolor=blue,citecolor=blue,urlcolor=blue]{hyperref}
\usepackage{xcolor}
\newcommand{\R}{\mathbb R}
\newcommand{\eps}{\varepsilon}
\newcommand{\Om}{\Omega}
\newcommand{\D}{\mathcal D}
\newtheorem{theorem}{Theorem}[section]
\newtheorem{proposition}[theorem]{Proposition}
\newtheorem{lemma}[theorem]{Lemma}
\numberwithin{equation}{section} \emergencystretch=2em
\title[Two thresholds in the mixed Brezis--Nirenberg problem]{Two Distinct Thresholds and Saddle-Node Bifurcation in Mixed Local--Nonlocal Brezis--Nirenberg Problems}
 \author{Khaled Khachnaoui}
\makeatletter
\@ifundefined{subjclassname@2020}{%
  \@namedef{subjclassname@2020}{2020 Mathematics Subject Classification}}{}
\makeatother 
\date{}
\begin{document}
\begin{abstract}
We study the critical Brezis--Nirenberg equation driven by
$-\Delta+\varepsilon(-\Delta)^s$ on a smooth bounded domain in
$\mathbb R^5$, with zero exterior data and $0<s<1$. As
$\varepsilon\downarrow0$, we determine the sharp leading term of the
threshold $\lambda_{\rm var}$ above which the infimum of the
perturbed Sobolev quotient falls below the Euclidean best constant.
Near each nondegenerate global minimum of the Robin function, a
Lyapunov--Schmidt reduction yields a local saddle-node of positive
concentrating solutions at a lower parameter $\lambda_{\rm fold}$.
Both thresholds have order $\varepsilon^{1/(1+2s)}$, and their ratio
$\lambda_{\rm fold}/\lambda_{\rm var}$ converges to
$\big((3/2)^{2s}(1-s)\big)^{1/(1+2s)}<1$ independently of the
domain. Between the two thresholds, both branches lie above the
Sobolev energy level. The solutions on the smaller and larger scales
have Morse indices two and one, respectively. For $m$ distinct
nondegenerate global minima, we obtain at least $2m$ nondegenerate
positive solutions on a common parameter interval.
\end{abstract}
\maketitle
\section{Introduction and Main Results}
\label{sec:introduction}

Let $\Om\subset\R^5$ be a smooth bounded connected domain and
$0<s<1$ be fixed. For $\eps>0$ and $\lambda>0$, consider
\begin{equation}\label{eq:problem}
 \begin{cases}
 -\Delta u+\eps(-\Delta)^su=\lambda u+u^{7/3}
       &\text{in }\Om,\\
 u>0 &\text{in }\Om,\\
 u=0 &\text{in }\R^5\setminus\Om .
 \end{cases}
\end{equation}

Can two positive solutions coexist even when the perturbed Sobolev
quotient cannot be lowered below the Euclidean best constant? We
answer this question for \eqref{eq:problem} as $\eps$ and $\lambda$
tend to zero together. The threshold for strict improvement is
determined by minimization over the whole energy space. The
appearance of two concentrating solutions is governed by a different
condition, namely stationarity with respect to their width. We show
that the latter occurs first near a nondegenerate global minimum of
the Robin function. Throughout, solutions are weak solutions in
$H_0^1(\Om)$ with zero extension, and positivity is understood
almost everywhere.

\subsection{Background and motivation}

The classical Brezis--Nirenberg problem, introduced in the seminal
work of Br\'ezis and Nirenberg \cite{BN}, constitutes a fundamental
model for understanding the interplay between critical Sobolev
growth, lower-order perturbations and the loss of compactness. In
dimensions $N\geq4$, they established the existence of a positive
solution for every $0<\lambda<\lambda_1(-\Delta,\Om)$, where
$\lambda_1(-\Delta,\Om)$ denotes the first Dirichlet eigenvalue of
the Laplacian. A central ingredient of their variational approach is
the strict improvement of the Sobolev quotient below the optimal
Euclidean constant, which restores compactness at the corresponding
minimizing level.

The asymptotic behavior of solutions as $\lambda\downarrow0$ reveals
a close connection between concentration phenomena and the geometry
of the underlying domain. In a pioneering contribution, Rey
\cite{Rey} identified the critical points of the Robin function as
possible concentration points and constructed concentrating
solutions near nondegenerate critical points in dimensions $N\geq5$.
Subsequently, Frank, K\"onig and Kova\v{r}\'ik \cite{FKK} obtained
sharp energy asymptotics for the higher-dimensional
Brezis--Nirenberg problem and provided a precise description of the
concentration behavior of almost minimizers. These contributions
established the importance of the regular part of the Dirichlet
Green function in determining both the location and the scale of
concentration.

The fractional counterpart of the Brezis--Nirenberg problem has
generated substantial interest in recent years. Servadei and
Valdinoci \cite{RS1,RS2} developed an existence theory for critical
equations driven by nonlocal operators, revealing the delicate
dependence of the variational structure on the fractional order and
the ambient dimension. In the low-dimensional regime, De Nitti and
K\"onig \cite{NN} investigated critical functions and derived sharp
blow-up asymptotics for the fractional Brezis--Nirenberg problem.
Their analysis further clarified the role of the fractional Robin
function in the characterization of critical potentials and the
concentration of almost minimizers.

Related developments have recently emerged in the study of critical
problems involving nonlocal nonlinearities. Wu and Yang \cite{YW}
investigated blow-up asymptotics for a critical Hartree-type
Br\'ezis--Nirenberg problem in dimension three. More recently,
Vaira, Wu and Yang \cite{VWY} studied fractional Hartree
Brezis--Nirenberg problems in the low-dimensional range $2s<N<4s$.
In particular, they established an equivalence between the strict
improvement of the Hartree--Sobolev quotient, the attainment of its
infimum and the negativity of the associated Robin function at some
point of the domain. These results provide further insight into the
interaction between critical nonlinearities, nonlocal diffusion and
the geometry of the underlying domain. We also refer to Servadei
\cite{Servadei} for a recent survey of classical and nonlocal
Brezis--Nirenberg problems.

Of particular relevance to the present work is the contribution of
Biagi, Dipierro, Valdinoci and Vecchi \cite{BDVV}, who investigated
critical equations associated with mixed local and nonlocal
operators. They proved that the optimal constant in the
corresponding mixed Sobolev inequality coincides with the classical
Euclidean Sobolev constant and is never attained. Furthermore, in
the case of a linear perturbation, their Theorem~1.4 establishes the
existence of positive solutions in a suitable interval below the
first eigenvalue of the mixed operator. Their results raise a
natural question concerning the asymptotic structure of the
existence regime when the coefficient of the fractional diffusion
tends to zero.

In the present paper, we investigate this question in the singular
perturbation regime in which $\eps$ and $\lambda$ simultaneously
approach zero. More precisely, we seek to determine whether the
onset of concentrating positive solutions necessarily coincides with
the strict improvement of the optimal Sobolev quotient. This
question requires a careful distinction between two variational
mechanisms. The first is governed by the minimization of the
perturbed Sobolev quotient over the entire energy space, whereas the
second is determined by the emergence of stationary points of a
finite-dimensional reduced energy.

The origin of this distinction can be understood through the
asymptotic expansion of the energy along a family of projected
Sobolev bubbles. In dimension five, for a bubble of width $\delta>0$
centered at an interior point $\xi\in\Om$, the leading-order
contributions arise from the boundary interaction, the fractional
diffusion and the linear perturbation. Their respective orders are
\[
 R(\xi)\delta^3,\qquad
 \eps\delta^{2-2s},\qquad
 -\lambda\delta^2,
\]
where $R$ denotes the Robin function associated with the Dirichlet
Laplacian. For every fixed $\eps>0$, the positive fractional
contribution dominates the negative linear perturbation as
$\delta\downarrow0$. On the other hand, after division by
$\delta^2$, the boundary contribution increases with the
concentration scale, while the fractional contribution decreases.
Balancing these competing effects leads to the distinguished scaling
\[
 \delta\asymp\eps^{\frac{1}{1+2s}},
 \qquad
 \lambda\asymp\eps^{\frac{1}{1+2s}},
\]
under which all three contributions enter the leading-order energy
expansion.

The central objective of this work is to establish a sharp
separation between the global variational threshold $\lambda_{\rm
var}(\eps)$ and the local saddle-node bifurcation threshold
$\lambda_{\rm fold}(\eps)$. By combining quantitative Sobolev
stability, sharp concentration estimates and a differentiable
Lyapunov--Schmidt reduction, we derive explicit asymptotic formulas
for both thresholds. Although their leading coefficients depend on
the geometry of the domain, their limiting ratio depends exclusively
on the fractional order $s$. This separation gives rise to a
parameter interval in which distinct nondegenerate positive
solutions coexist above the critical Sobolev energy level, with
different concentration scales and different Morse indices.

\subsection{The global variational threshold}

We extend $H_0^1(\Om)$ functions by zero. With the unitary Fourier
transform using phase $e^{-ix\cdot\zeta}$, put
\[
 [u]_s^2=\int_{\R^5}|\zeta|^{2s}|\widehat u(\zeta)|^2\,d\zeta,
 \qquad p=10/3,\qquad
 \D(u)=\|\nabla u\|_2^2-S\|u\|_p^2 ,
\]
where $S$ is the optimal Euclidean Sobolev constant. Thus the
fractional operator is the whole-space multiplier on zero
extensions. Set
\begin{equation}\label{eq:lambda}
 \lambda_{\rm var}(\eps)=
 \inf_{0\ne u\in H_0^1(\Om)}
 \frac{\D(u)+\eps[u]_s^2}{\|u\|_2^2}.
\end{equation}
The infimum of the quotient $(\|\nabla
u\|_2^2+\eps[u]_s^2-\lambda\|u\|_2^2)/\|u\|_p^2$ is strictly below
$S$ exactly when $\lambda>\lambda_{\rm var}$. For
$\lambda\le\lambda_{\rm var}$ it equals $S$, by testing with
shrinking interior bubbles. This characterization alone does not
exclude critical points above the compactness level.

Normalize the Green function by $G(x,\xi)=(3|\mathbb
S^4|)^{-1}|x-\xi|^{-3}-H(x,\xi)$, where $-\Delta
G(\cdot,\xi)=\delta_\xi$ with zero boundary data. Write
$R(\xi)=H(\xi,\xi)$ and $R_*=\min_\Om R>0$. We use the Sobolev
optimizers of Talenti \cite{Talenti},
\[
 U(x)=15^{3/4}(1+|x|^2)^{-3/2},\qquad
 U_{\delta,\xi}(x)=\delta^{-3/2}U((x-\xi)/\delta).
\]
Then $-\Delta U=U^{7/3}$. Define
\[
 A=\left(\int_{\R^5} U^{7/3}\right)^2,\qquad
 B=[U]_s^2,\qquad C=\int_{\R^5} U^2,\qquad
 \rho=\eps^{1/(1+2s)}.
\]
All three constants are finite and positive. In particular, the
choice of dimension ensures that $U\in L^2(\R^5)$.

We write $Q_\eps(u)$ for the quotient on the right of
\eqref{eq:lambda}. Our first result identifies the scale and
location of every normalized almost minimizer.

\begin{theorem}\label{thm:threshold}
As $\eps\downarrow0$,
\begin{equation}\label{eq:asymptotic}
 \lambda_{\rm var}(\eps)=\rho\,\Lambda_{\rm var}+O(\rho^{3/2}),
 \qquad
 \Lambda_{\rm var}=\min_{t>0}\frac{AR_*t+Bt^{-2s}}{C}.
\end{equation}
Every nonnegative family with $Q_\eps(u_\eps)=\lambda_{\rm
var}(\eps)+o(\rho)$, normalized by $\|u_\eps\|_p=\|U\|_p$, is
asymptotic in the homogeneous $H^1(\R^5)$ norm to a bubble
$U_{\delta_\eps,\xi_\eps}$ with
\[
 R(\xi_\eps)\to R_*,\qquad
 \frac{\delta_\eps}{\rho}\to
 t_{\rm var}=\left(\frac{2sB}{AR_*}\right)^{1/(1+2s)} .
\]
\end{theorem}

For all sufficiently small $\eps>0$ the threshold is attained.
Proposition~\ref{prop:endpoint} establishes compactness of
normalized nonnegative minimizing sequences for each fixed such
$\eps$.

The upper bound follows by projecting a bubble onto $H_0^1(\Om)$.
The lower bound requires control of arbitrary almost minimizers. The
stability inequality of Bianchi and Egnell \cite{BE} first bounds
the distance to the family of Euclidean optimizers. The gradient
energy outside $\Om$ then gives an upper bound on the width, while
the fractional term gives a lower bound. Together these estimates
keep the centers in a compact subset of $\Om$. This allows us to
recover the exact Robin coefficient in the lower bound without
assuming that $R$ has isolated minima.

\subsection{Stationary scales and the effective saddle-node}

Let $P$ be the orthogonal projection in the Dirichlet norm onto the
zero extensions of $H_0^1(\Om)$. Write $u^+=\max\{u,0\}$ and
\[
 J_{\eps,\lambda}(u)=\tfrac12
 \big(\|\nabla u\|_2^2+\eps[u]_s^2-\lambda\|u\|_2^2\big)
 -\tfrac1p\int_\Om (u^+)^p\,dx .
\]
For $\delta=\rho t$ and $\lambda=\rho\Lambda$, the projected bubble
has the expansion
\[
 J_{\eps,\rho\Lambda}(PU_{\rho t,\xi})
 =\frac{S^{5/2}}{5}+\rho^3 F_\Lambda(t,\xi)+o(\rho^3),
\]
locally in $C^3$ with respect to
$(t,\xi,\Lambda)\in(0,\infty)\times\Om \times(0,\infty)$, where
\begin{equation}\label{eq:F}
 F_\Lambda(t,\xi)=\tfrac12
 \left(AR(\xi)t^3+Bt^{2-2s}-C\Lambda t^2\right).
\end{equation}
Fix a global minimum $\xi_*$ of $R$. Define
\[
 h(t)=\frac{AR_*t+Bt^{-2s}}{C},\qquad
 g(t)=h(t)+\frac t2h'(t)
 =\frac{3AR_*t+2(1-s)Bt^{-2s}}{2C}.
\]
The identity
\[
 F_\Lambda(t,\xi_*)=\tfrac12Ct^2(h(t)-\Lambda),
 \qquad
 \partial_t F_\Lambda(t,\xi_*)=Ct(g(t)-\Lambda)
\]
explains why the two thresholds differ. The sign of the energy
correction is governed by $h$, while the number of stationary scales
is governed by $g$. The following proposition establishes a strict
separation between the two effective thresholds and reveals that
their ratio depends exclusively on the fractional order $s$,
independently of the geometry of the domain.
\begin{proposition}
\label{prop:introfold} Assume that $D^2R(\xi_*)$ is positive
definite. Set $\Lambda_{\rm fold}=\min_{t>0}g(t)$. Then
\begin{equation}\label{eq:ratio}
 \frac{\Lambda_{\rm fold}}{\Lambda_{\rm var}}
 =\left((3/2)^{2s}(1-s)\right)^{1/(1+2s)}<1 .
\end{equation}
At $\xi_*$ the scale equation has no positive root below
$\Lambda_{\rm fold}$, a double root at equality and two roots
$t_-<t_+$ above it. The corresponding critical points of $F_\Lambda$
have Morse indices one and zero, respectively. For $\Lambda_{\rm
fold}<\Lambda<\Lambda_{\rm var}$ both critical values are positive.
At $\Lambda=\Lambda_{\rm var}$ the larger scale equals $t_{\rm var}$
and its critical value vanishes.
\end{proposition}

Although each threshold depends on the domain through $R_*$, their
ratio depends only on $s$. For example, when $s=1/2$, the two
constants are $\sqrt{3AR_*B}/C$ and $2\sqrt{AR_*B}/C$. The ratio is
$\sqrt{3}/2$ for every domain satisfying the hypothesis of
Proposition~\ref{prop:introfold}.

\subsection{A local saddle-node for the equation}

Let $t_0$ be the unique minimizer of $g$. We consider profiles
$PU_{\rho t,\xi}+\phi$ with $\phi$ small in $X=H_0^1(\Om)$ and
Dirichlet orthogonal to the six scale and translation derivatives of
the projected bubble.

\begin{theorem}\label{prop:introtransfer}
Under the hypotheses of Proposition~\ref{prop:introfold}, for all
sufficiently small $\eps$ the positive weak solutions in this class
near $(t_0,\xi_*,\Lambda_{\rm fold})$ form a curve with a
nondegenerate fold at
\[
 \lambda_{\rm fold}(\eps)
 =\rho\big(\Lambda_{\rm fold}+O(\rho^{\gamma_s})\big)
 <\lambda_{\rm var}(\eps),\qquad
 \gamma_s=\min\{1,1/2+s\}.
\]
Locally there are two such solutions above the fold, one at it, and
none below it.
\end{theorem}

Theorem~\ref{thm:reduce5} estimates the corrected energy in $C^3$.
Proposition~\ref{prop:graph6} continues both branches through
$\lambda_{\rm var}(\eps)$, and Proposition~\ref{prop:energies6}
quantifies their energy difference near the fold. If every global
minimum of $R$ is nondegenerate, Theorem~\ref{thm:firstcross6}
identifies the variational threshold with the first crossing of
$S^{5/2}/5$ among the larger-scale branches. The solution count is
restricted to the specified concentrating profiles.

The full Morse indices on the smaller and larger scales are two and
one, respectively. At the fold the kernel has dimension one and a
simple eigenvalue crosses zero transversely
(Theorem~\ref{thm:index7} and Proposition~\ref{prop:cross7}). If $R$
has $m$ distinct nondegenerate global minima,
Theorem~\ref{thm:multiple7} gives at least $2m$ nondegenerate
positive solutions above the Sobolev energy in the common interval
between the largest of these folds and the variational threshold.

\section{Variational Framework and Sharp Sobolev Stability}
\label{sec:framework}

Throughout this section $\Om\subset\R^5$ is a smooth bounded domain,
$0<s<1$, $p=10/3$ and $\rho=\eps^{1/(1+2s)}$. We identify
$X=H_0^1(\Om)$ with its zero extensions in $H^1(\R^5)$ and use
$\|u\|_X=\|\nabla u\|_2$. All functions are real. With the unitary
Fourier transform and phase $e^{-ix\cdot\zeta}$, set
\[
 \mathcal B_s(u,v)=\int_{\R^5}|\zeta|^{2s}
 \widehat u(\zeta)\overline{\widehat v(\zeta)}\,d\zeta,\qquad
 [u]_s^2=\mathcal B_s(u,u).
\]
The difference quotient formula \cite[Proposition~3.4]{DPV} gives
\[
 [u]_s^2=\frac{c_{5,s}}{2}\iint_{\R^5\times\R^5}
 \frac{|u(x)-u(y)|^2}{|x-y|^{5+2s}}\,dx\,dy,\qquad
 c_{5,s}=\frac{4^s\Gamma(5/2+s)}{\pi^{5/2}|\Gamma(-s)|}.
\]
In particular $[|u|]_s\le [u]_s$. H\"older's inequality in Fourier
space and Plancherel's identity yield
\begin{equation}\label{eq:interpolation}
 [v]_s^2\le\|v\|_2^{2(1-s)}\|\nabla v\|_2^{2s}
 \qquad(v\in H^1(\R^5)).
\end{equation}
Thus weak convergence in $X$ implies strong convergence in
$H^s(\R^5)$ by Rellich compactness. By Poincar\'e's inequality,
\[
 a_\eps(u,v)=\int_\Om\nabla u\cdot\nabla v\,dx+\eps\mathcal B_s(u,v)
\]
induces a norm equivalent to $\|\cdot\|_X$, uniformly for
$0\le\eps\le1$. Define
\[
 \lambda_1(\eps)=\inf_{u\in X\setminus\{0\}}
 \frac{a_\eps(u,u)}{\|u\|_2^2},\qquad
 J_{\eps,\lambda}(u)=\frac{a_\eps(u,u)-\lambda\|u\|_2^2}{2}
 -\frac1p\int_\Om (u^+)^p\,dx .
\]
The embedding $X\hookrightarrow L^p(\Om)$ gives $J_{\eps,\lambda}
\in C^2(X)$. Its critical points satisfy
\[
 a_\eps(u,v)=\lambda\int_\Om uv\,dx+\int_\Om(u^+)^{p-1}v\,dx
 \qquad(v\in X).
\]
For $\lambda<\lambda_1(\eps)$ they are nonnegative. Indeed, testing
with $u^-=\max\{-u,0\}$ and using $\mathcal B_s(u^+,u^-)\le0$ gives
$a_\eps(u^-,u^-)\le\lambda\|u^-\|_2^2$.

Let $S$ be the best constant in $S\|v\|_p^2\le\|\nabla v\|_2^2$ on
$\dot H^1(\R^5)$, the completion of $C_c^\infty(\R^5)$ in the
Dirichlet norm. Write
\[
 \D(v)=\|\nabla v\|_2^2-S\|v\|_p^2,\qquad
 Q_\eps(u)=\frac{\D(u)+\eps[u]_s^2}{\|u\|_2^2},\qquad
 \lambda_{\rm var}(\eps)=\inf_{X\setminus\{0\}}Q_\eps .
\]
We use the family of Sobolev optimizers \cite{Talenti}
\[
 U(x)=15^{3/4}(1+|x|^2)^{-3/2},\qquad
 U_{\delta,\xi}(x)=\delta^{-3/2}U((x-\xi)/\delta).
\]
Since $U\in H^1(\R^5)$, the constants $C=\|U\|_2^2$ and $B=[U]_s^2$
are finite. Direct scaling gives $\|U_{\delta,\xi}\|_2^2=C\delta^2$
and $[U_{\delta,\xi}]_s^2=B\delta^{2-2s}$.

\begin{lemma}\label{lem:level}
For $\eps>0$ one has $0<\lambda_{\rm var}(\eps)<\lambda_1(\eps)$.
Moreover, if
\[
 S_{\eps,\lambda}=\inf_{u\in X\setminus\{0\}}
 \frac{a_\eps(u,u)-\lambda\|u\|_2^2}{\|u\|_p^2},
\]
then $S_{\eps,\lambda}=S$ for $\lambda\le\lambda_{\rm var}(\eps)$
and $S_{\eps,\lambda}<S$ for $\lambda>\lambda_{\rm var}(\eps)$.
\end{lemma}
\begin{proof}
Choose $L>0$ so that $\Om\subset B_L(0)$. Restricting the double
integral to $x\in\Om$ and $2L<|y|<3L$ yields $[u]_s^2\ge c\|u\|_2^2$
for some $c>0$. This proves positivity. The direct method gives a
minimizer for $\lambda_1(\eps)$. Evaluating $Q_\eps$ there gives the
strict upper bound. For each nonzero $u\in X$,
\[
 \frac{a_\eps(u,u)-\lambda\|u\|_2^2}{\|u\|_p^2}-S
 =\frac{\|u\|_2^2}{\|u\|_p^2}\big(Q_\eps(u)-\lambda\big).
\]
Finally, dilate any nonzero $\phi\in C_c^\infty(\R^5)$ into an
interior ball using the scaling of $U_{\delta,\xi}$. As
$\delta\downarrow0$ the fractional and mass terms vanish. Taking the
infimum over $\phi$ gives $S_{\eps,\lambda}\le S$, as in the mixed
Sobolev problem of \cite{BDVV}.
\end{proof}

Let $\mathcal M=\{bU_{\delta,\xi}:b\in\R,\ \delta>0,\ \xi\in\R^5\}$.
The stability theorem of Bianchi and Egnell \cite{BE} gives a
dimensional constant $\beta>0$ such that
\begin{equation}\label{eq:BE}
 \D(v)\ge\beta\inf_{V\in\mathcal M}\|\nabla(v-V)\|_2^2
 \qquad(v\in\dot H^1(\R^5)).
\end{equation}
We only use positivity of $\beta$. The following estimate applies to
a full sublevel of $Q_\eps$, including functions that satisfy no
Euler--Lagrange equation.

The following proposition combines the quantitative stability of the
Sobolev inequality with the competing effects of the boundary and
fractional diffusion to establish uniform control of the
concentration scale and to exclude concentration near the boundary
for normalized functions in the low sublevels of $Q_\eps$.
\begin{proposition}\label{prop:localization}
Fix $M>0$. There exist $k,K_0,d_0,\eps_0>0$, depending only on
$M,s,\Om$, with the following property. If $0<\eps<\eps_0$, $u\in
X$, $u\ge0$, $\|u\|_p=\|U\|_p$ and $Q_\eps(u)\le M\rho$, then there
are $b>0$, $\delta>0$ and $\xi\in\Om$ such that
\begin{align}
 k\rho\le\delta\le K_0\rho,\qquad&
 \operatorname{dist}(\xi,\partial\Om)\ge d_0,
 \label{eq:width}\\
 |b-1|+\|\nabla(u-bU_{\delta,\xi})\|_2
 &\le K_0\rho^{3/2}.\label{eq:errorbubble}
\end{align}
Uniformly on this sublevel, as $\eps\downarrow0$,
\begin{equation}\label{eq:masslimit}
 \|u\|_2^2=(C+o(1))\delta^2,\qquad
 [u]_s^2=(B+o(1))\delta^{2-2s}.
\end{equation}
\end{proposition}
\begin{proof}
Work along an arbitrary sequence $\eps\downarrow0$ of admissible
pairs and suppress indices. Constants denoted by $c,L'>0$ may change
from line to line. Set $m=\|u\|_2$. By normalization $m$ is bounded,
and
\begin{equation}\label{eq:small-deficit}
 \D(u)+\eps[u]_s^2\le M\rho m^2 .
\end{equation}
By \eqref{eq:BE} choose $V=U_{\delta,\xi}$ and $b\in\R$ with
$\|\nabla(u-bV)\|_2\le L'\sqrt\rho\,m$. Sobolev's inequality and the
normalization imply $\big||b|-1\big|\le L'\sqrt\rho\,m$.
Nonnegativity excludes $b\le0$ for small $\eps$. The $L^p$ mass of
$V$ outside $\Om$ tends to zero. Boundedness of $\Om$ first forces
$\delta\to0$. Otherwise the rescaled domain has bounded volume and
captures strictly less than the full mass of the positive radial
decreasing $U^p$. The uniform exterior ball condition then forces
$\xi\in\Om$ and $d/\delta\to\infty$, where
$d=\operatorname{dist}(\xi,\partial\Om)$. Indeed if the center lies
outside at distance at least $\delta$, its ball of radius $\delta$
is exterior. If its distance to the boundary on either side is
$O(\delta)$, an exterior ball of radius comparable to $\delta$ lies
within $O(\delta)$ of the center. Both cases contradict vanishing
exterior mass.

On $\Om$, H\"older and Sobolev give $\|u-bV\|_{2,\Om}\le
L'\sqrt\rho\,m$. Since $d/\delta\to\infty$, $m=(\sqrt
C+o(1))\delta$. Two estimates now pin down the scale. An exterior
ball of radius $a d$ tangent at a nearest boundary point, with $a>0$
fixed sufficiently small, lies at distances between $d$ and
$(1+2a)d$ from $\xi$. Integrating the explicit gradient there yields
\[
 c(\delta/d)^3\le\int_{\Om^c}|\nabla V|^2
 \le L'\rho\delta^2 .
\]
Thus $\delta\le L'\rho d^3$. Conversely, the rescaled functions
$\delta^{3/2}u(\xi+\delta\,\cdot)$ converge to $U$ in the Dirichlet
norm and in $L^2(\R^5)$. For the latter assertion use the interior
estimate above and the vanishing $L^2$ tail of $U$ outside radius
$d/\delta$. Interpolation gives $[u]_s^2=(B+o(1))\delta^{2-2s}$. By
\eqref{eq:small-deficit}, $\delta^{2s}\ge c\eps/\rho=c\rho^{2s}$.
Hence $\delta\asymp\rho$ and $d$ is bounded away from zero.

Returning to the amplitude and gradient estimates gives
\eqref{eq:errorbubble}. The estimates hold uniformly since the
sequence was arbitrary.
\end{proof}

\begin{proposition}\label{prop:endpoint}
For all sufficiently small $\eps>0$, the infimum defining
$\lambda_{\rm var}(\eps)$ is attained. Every nonnegative minimizing
sequence normalized by $\|u_n\|_p=\|U\|_p$ is relatively compact in
$X$ for each such fixed $\eps$. At $\lambda=\lambda_{\rm var}(\eps)$
the quotient $S_{\eps,\lambda}$ therefore has a nonnegative
minimizer, which after multiplication by a positive scalar is a
critical point of $J_{\eps,\lambda}$ of energy $S^{5/2}/5$.
\end{proposition}
\begin{proof}
First we show $\lambda_{\rm var}(\eps)\le M_0\rho$ with $M_0$
independent of $\eps$. Fix $\xi\in\Om$ and a smooth cutoff $\eta$
supported in $\Om$ and equal to one near $\xi$. For $v=\eta
U_{\rho,\xi}$ the explicit decay of $U$ gives
\[
 \|\nabla v\|_2^2=\|\nabla U\|_2^2+O(\rho^3),\quad
 \|v\|_p^p=\|U\|_p^p+O(\rho^5),\quad
 \|v\|_2^2=(C+o(1))\rho^2 .
\]
Indeed, off a fixed ball around $\xi$ the bubble and its gradient
are bounded by constant multiples of $\rho^{3/2}|x-\xi|^{-3}$ and
$\rho^{3/2}|x-\xi|^{-4}$, respectively. By \eqref{eq:interpolation},
$\eps[v]_s^2=O(\rho^3)$, proving the bound.

Apply Proposition~\ref{prop:localization} with $M=M_0+1$ and fix
$\eps$ sufficiently small. A minimizing sequence can be taken
nonnegative by passing to the modulus and normalized by homogeneity.
For large $n$, $Q_\eps(u_n)\le M\rho$, so $\|u_n\|_2\ge c\rho>0$ by
\eqref{eq:width} and \eqref{eq:masslimit}. The normalization and
\eqref{eq:small-deficit} bound $u_n$ in $X$. After extraction,
$u_n\rightharpoonup u$ in $X$ and $u_n\to u$ strongly in $L^2$ and
$H^s$, as well as almost everywhere. In particular $u\ne0$.

Put $\lambda=\lambda_{\rm var}(\eps)$,
$T(v)=a_\eps(v,v)-\lambda\|v\|_2^2$ and $w_n=u_n-u$. By
Lemma~\ref{lem:level}, $T(v)\ge S\|v\|_p^2$. Quadratic splitting and
the minimizing property give
\[
 S\|U\|_p^2+o(1)=T(u_n)=T(u)+T(w_n)+o(1)
 \ge S\big(\|u\|_p^2+\|w_n\|_p^2\big)+o(1).
\]
By the Br\'ezis--Lieb lemma \cite{BL},
$\|U\|_p^p=\|u\|_p^p+\|w_n\|_p^p+o(1)$. Since $2/p<1$ and
$\|u\|_p>0$, strict subadditivity of $r^{2/p}$ on positive arguments
forces $\|w_n\|_p\to0$. Hence $T(u)=S\|u\|_p^2$ and $T(w_n)\to0$.
Coercivity follows from $\lambda<\lambda_1(\eps)$, giving strong
convergence in $X$. Finally, differentiating the quotient gives the
weak equation with right-hand nonlinear term
$S\|u\|_p^{2-p}u^{p-1}$. Multiplication of $u$ by
$(S\|u\|_p^{2-p})^{1/(p-2)}$ gives the asserted critical point. Its
energy is $(1/2-1/p)S^{p/(p-2)}=S^{5/2}/5$.
\end{proof}

\section{Sharp Asymptotics of the Variational Threshold}
\label{sec:threshold}

The localization estimate places the width of every almost minimizer
between two fixed multiples of $\rho$. To identify the precise
multiple, we need the coefficient of the boundary contribution to
the Sobolev deficit. We follow the projection method used in the
local problem \cite{Rey,FKK} and estimate the fractional energy on
the whole space, including the exterior of $\Om$.

Write $K=\int_{\R^5}U^p=S^{5/2}$ and $a=\int_{\R^5}U^{p-1}=\sqrt A$.
Integrating $-\Delta U=U^{p-1}$ over balls and taking the limit of
the boundary flux gives $a=3|\mathbb S^4|15^{3/4}$. For
$V=U_{\delta,\xi}$ let $W=PV$, where $P$ is the Dirichlet orthogonal
projection onto $X=H_0^1(\Om)$ in $\dot H^1(\R^5)$. Thus $-\Delta
W=V^{p-1}$ in $\Om$ and $W=0$ outside $\Om$. We always extend $W$ by
zero before taking a fractional seminorm.

\begin{lemma}\label{lem:projection}
Uniformly for $\xi$ in any fixed compact subset of $\Om$, as
$\delta\downarrow0$,
\begin{align}
 \|\nabla W\|_2^2&=K-AR(\xi)\delta^3+O(\delta^4),
 \label{eq:gradproject}\\
 \int_\Om W^p\,dx&=K-pAR(\xi)\delta^3+O(\delta^4),
 \label{eq:pproject}\\
 \D(W)&=AR(\xi)\delta^3+O(\delta^4),\qquad
 \|\D'(W)\|_{X^*}=O(\delta^3),\label{eq:projectdef}\\
 \|V-W\|_{H^1(\R^5)}&=O(\delta^{3/2}).
 \label{eq:projectH}
\end{align}
Here $\D'(W)$ is restricted to variations in $X$.
\end{lemma}
\begin{proof}
The maximum principle gives $0\le W\le V$. On $\partial\Om$,
$H(x,\xi)=(3|\mathbb S^4|)^{-1}|x-\xi|^{-3}$. Expanding $V$ there
and applying the maximum principle to the harmonic difference yields
\[
 V-W=a\delta^{3/2}H(\cdot,\xi)+O(\delta^{7/2})
 \quad\text{uniformly in }\Om .
\]
The regular part is uniformly bounded for the centers considered
here. Interior gradient estimates near $\xi$ and boundedness away
from $\xi$ give $|H(x,\xi)-R(\xi)|\le L|x-\xi|$ throughout $\Om$.
The letter $L$ denotes a positive constant that may change between
estimates. Since $\int_{\R^5}|y|U^{p-1}(y)\,dy<\infty$, we have
\[
 \int_\Om V^{p-1}\,dx=a\delta^{3/2}+O(\delta^{7/2}),
 \qquad
 \int_\Om |x-\xi|V^{p-1}\,dx=O(\delta^{5/2}).
\]
Consequently
\[
 I:=\int_\Om V^{p-1}(V-W)\,dx=AR(\xi)\delta^3+O(\delta^4).
\]
Testing the projection equation with $W$ gives $\|\nabla
W\|_2^2=\int_\Om V^p\,dx-I$. The omitted tail of $V^p$ is
$O(\delta^5)$, proving \eqref{eq:gradproject}. Taylor's inequality
gives
\[
 \left|\int_\Om(W^p-V^p)\,dx+pI\right|
 \le L\delta^3\int_\Om V^{4/3}\,dx=O(\delta^5),
\]
where $V^{4/3}=15\delta^2(\delta^2+|x-\xi|^2)^{-2}$. This proves
\eqref{eq:pproject}. As $SK^{2/p-1}=1$, it follows that
$S\|W\|_p^2=K-2AR(\xi)\delta^3+O(\delta^4)$.

For $\phi\in X$,
\[
 \tfrac12\D'(W)[\phi]=
 \int_\Om\big(V^{p-1}-S\|W\|_p^{2-p}W^{p-1}\big)\phi\,dx .
\]
The scalar factor $S\|W\|_p^{2-p}$ equals $1+O(\delta^3)$. Moreover,
\[
 \|V^{p-1}-W^{p-1}\|_{L^{10/7}(\Om)}
 \le L\delta^{3/2}\|V^{4/3}\|_{L^{10/7}(\Om)}
 =O(\delta^3),
\]
by scaling and $U^{4/3}\in L^{10/7}(\R^5)$. Sobolev's inequality
proves the dual estimate. Finally, orthogonality gives
$\|\nabla(V-W)\|_2^2=K-\|\nabla W\|_2^2$. The interior harmonic
estimate and $\int_{\Om^c}V^2\,dx=O(\delta^3)$ give the required
$L^2$ bound.
\end{proof}

Define
\[
 \Phi(t,\xi)=\frac{AR(\xi)t+Bt^{-2s}}{C},\qquad t>0.
\]
The function $\Phi$ describes both the projected trial functions and
the lower bound for the entire low sublevel of $Q_\eps$.

\begin{proposition}\label{prop:envelope}
Locally uniformly for $(t,\xi)\in(0,\infty)\times\Om$,
\begin{equation}\label{eq:upper3}
 \rho^{-1}Q_\eps(PU_{\rho t,\xi})=\Phi(t,\xi)+O(\rho^{1/2}).
\end{equation}
Fix $M>0$. If $u\ge0$, $\|u\|_p=\|U\|_p$ and $Q_\eps(u)\le M\rho$,
then the parameters supplied by Proposition~\ref{prop:localization}
satisfy, with $t=\delta/\rho$,
\begin{equation}\label{eq:lower3}
 \rho^{-1}Q_\eps(u)\ge\Phi(t,\xi)-L_M\rho^{1/2}
\end{equation}
for all sufficiently small $\eps$. The constant $L_M$ is independent
of $u$ and $\eps$.
\end{proposition}
\begin{proof}
For either $z=W$ or $z=u$ we have
$\|z-V\|_{H^1(\R^5)}=O(\rho^{3/2})$. Indeed, for $u$ use
$u-V=(u-bW)+(b-1)W+(W-V)$. The projection is contractive in the
Dirichlet norm, so $\|\nabla(u-bW)\|_2\le\|\nabla(u-bV)\|_2$. Now
apply Poincar\'e's inequality, \eqref{eq:errorbubble} and
\eqref{eq:projectH}. Since $\delta/\rho$ stays in a compact
subinterval of $(0,\infty)$, Fourier interpolation and scaling give
\begin{equation}\label{eq:twoerrors}
 \|z\|_2^2=C\delta^2(1+O(\rho^{1/2})),\qquad
 [z]_s^2=B\delta^{2-2s}(1+O(\rho^{1/2+s})).
\end{equation}
Using $\eps=\rho^{1+2s}$ and \eqref{eq:projectdef} now gives
\eqref{eq:upper3}.

For the lower bound, the error in the Dirichlet norm has square of
order $\rho^3$, precisely the order of the boundary term. To control
its sign, put $w=u-bW$. For $0\le r\le1$,
\[
 \|\nabla(bW+rw-bV)\|_2=O(\rho^{3/2}).
\]
The Hessian of $\D$ is Lipschitz along these segments relative to
$bV$, with a uniform constant. Indeed, $p=10/3>3$ and the first
three derivatives of $N(v)=\int_{\R^5}|v|^p$ satisfy
\[
 |N^{(j)}(v)[h_1,\ldots,h_j]|
 \le L\|v\|_p^{p-j}\prod_{i=1}^j\|h_i\|_p,\qquad 1\le j\le3,
\]
by H\"older's inequality. On the segments joining $bV$ to $bW+rw$,
the $L^p$ norms stay bounded above and away from zero. The chain
rule for $N^{2/p}$ and Sobolev's inequality therefore give a uniform
bound on the third derivative in the Dirichlet norm.

Since $\D$ has a global minimum at $bV$ in $\dot H^1(\R^5)$,
$\D''(bV)[w,w]\ge0$. Taylor expansion at $bW$ consequently gives
\begin{align*}
 \D(u)&=b^2\D(W)+b\D'(W)[w]+\tfrac12\D''(bV)[w,w]
          +O(\rho^{3/2}\|\nabla w\|_2^2)\\
 &\ge AR(\xi)\delta^3-L_M\rho^4 .
\end{align*}
Here the linear term is $O(\rho^{9/2})$ by \eqref{eq:projectdef} and
$b=1+O(\rho^{3/2})$. Combining this estimate with
\eqref{eq:twoerrors} proves \eqref{eq:lower3}.
\end{proof}

\begin{proof}[Proof of Theorem~\ref{thm:threshold}]
Let $h(t)=\Phi(t,\xi_*)$ for any minimum $\xi_*$ of $R$. The
function $h$ diverges at both endpoints and
$h''(t)=2s(1+2s)Bt^{-2s-2}/C>0$. Its unique minimum is given by
\begin{equation}\label{eq:explicit3}
 t_{\rm var}=\left(\frac{2sB}{AR_*}\right)^{1/(1+2s)},\qquad
 \Lambda_{\rm var}=\frac{1+2s}{C}
 \left(\frac{AR_*}{2s}\right)^{2s/(1+2s)}B^{1/(1+2s)} .
\end{equation}
Testing \eqref{eq:upper3} at $(t_{\rm var},\xi_*)$ proves the upper
bound. For the reverse inequality take $M>\Lambda_{\rm var}+1$. By
homogeneity and passage to the modulus, the infimum may be taken
over normalized nonnegative functions. For small $\eps$ the upper
bound allows us to restrict further to $Q_\eps\le M\rho$. Since
$\Phi\ge\Lambda_{\rm var}$, \eqref{eq:lower3} yields
\begin{equation}\label{eq:rate3}
 \lambda_{\rm var}(\eps)=\rho\Lambda_{\rm var}+O(\rho^{3/2}).
\end{equation}

To quantify the selection of the parameters, put
$e_\eps(u)=(Q_\eps(u)-\lambda_{\rm var}(\eps))/\rho$. On the same
sublevel, $t$ stays in a fixed compact interval of positive scales.
Enlarging it to contain $t_{\rm var}$ and using the positive minimum
of $h''$ there, we obtain
\begin{align*}
 \Phi(t,\xi)-\Lambda_{\rm var}
 &=h(t)-h(t_{\rm var})+\frac{At}{C}\big(R(\xi)-R_*\big)\\
 &\ge c_M\big((t-t_{\rm var})^2+R(\xi)-R_*\big).
\end{align*}
Thus \eqref{eq:lower3} and \eqref{eq:rate3} imply
\begin{equation}\label{eq:selection3}
 (t-t_{\rm var})^2+R(\xi)-R_*
 \le L_M\big(e_\eps(u)+\rho^{1/2}\big).
\end{equation}
For almost minimizers $e_\eps(u)\to0$. Together with
\eqref{eq:errorbubble} this proves the asserted concentration.
\end{proof}

For exact minimizers, \eqref{eq:selection3} gives
$|\delta/\rho-t_{\rm var}|=O(\rho^{1/4})$ and
$R(\xi)-R_*=O(\rho^{1/2})$. If every global minimum of $R$ is
nondegenerate, Taylor's theorem and compactness of the admissible
centers yield $\operatorname{dist}(\xi,\{R=R_*\})=O(\rho^{1/4})$.
The estimates concern the selected bubble parameters. No uniqueness
of minimizers is assumed.

\section{Projected Bubbles and Differentiable
Nonlocal Energy Expansions} \label{sec:expansions}

A derivative with respect to the center of a bubble of width $\rho
t$ can introduce a factor $\rho^{-1}$. To avoid this loss we change
variables near the center while keeping the boundary fixed. For the
fractional term the same change of variables must act on both points
of the interaction, including pairs with one point outside $\Om$.

Throughout this section $\eps=\rho^{1+2s}$, $\lambda=\rho\Lambda$,
$\delta=\rho t$, $V=U_{\delta,\xi}$, $W=PV$ and $E=V-W$. We write
$O_k(\rho^\gamma)$ for an estimate in $C^k$ with respect to
$q=(t,\xi,\Lambda)$ on any fixed compact subset of
$(0,\infty)\times\Om\times(0,\infty)$. Constants may depend on this
subset and on the fixed exponent $s$. The parameter $\rho$ is held
fixed when differentiating.

\begin{theorem}\label{thm:trialC3}
Let $\gamma_s=\min\{1,1/2+s\}$. Then
\begin{equation}\label{eq:trialC3}
 \rho^{-3}\left(J_{\eps,\rho\Lambda}(W)-\frac K5\right)
 =F_\Lambda(t,\xi)+O_3(\rho^{\gamma_s}),\qquad
 F_\Lambda(t,\xi)=\tfrac12
 \big(AR(\xi)t^3+Bt^{2-2s}-C\Lambda t^2\big).
\end{equation}
In particular the convergence holds for all mixed derivatives of
total order at most three.
\end{theorem}

Fix $(t_0,\xi_0)$ and choose $r>0$ with $\overline
B_{4r}(\xi_0)\subset\Om$. Take a smooth cutoff $\chi$ supported in
$B_{3r}(\xi_0)$ and equal to one on $B_{2r}(\xi_0)$. Set
\[
 T_q(x)=x+\chi(x)\big[\xi-\xi_0+(t/t_0-1)(x-\xi_0)\big],
 \qquad j_q=\det DT_q .
\]
In a sufficiently small parameter neighborhood,
$\|DT_q-I\|_\infty<1/2$. Thus $T_q$ is a uniformly bi-Lipschitz
diffeomorphism of $\R^5$ preserving $\Om$ and fixing its exterior.
Write $\widetilde f=f\circ T_q$. On $B_{2r}(\xi_0)$ we have
\begin{equation}\label{eq:fixedcore}
 \widetilde V=(t/t_0)^{-3/2}V_0,\qquad
 V_0=U_{\rho t_0,\xi_0},\qquad j_q=(t/t_0)^5 .
\end{equation}
A finite covering suffices on each compact parameter set.

\begin{lemma}\label{lem:transport}
In these coordinates, uniformly for $|\alpha|\le3$,
\begin{align}
 \|\partial_q^\alpha\widetilde E\|_{H^1(\R^5)}
 +\|\partial_q^\alpha\widetilde E\|_{L^\infty(\Om)}
 &\le L\rho^{3/2},\label{eq:transportE}\\
 \|\partial_q^\alpha\widetilde V\|_2
 +\rho\|\nabla\partial_q^\alpha\widetilde V\|_2
 &\le L\rho .\label{eq:transportV}
\end{align}
In $\Om$ one also has, with $a=\sqrt A$,
\begin{equation}\label{eq:transportH}
 \widetilde E=a\delta^{3/2}H(T_q(\cdot),\xi)+O_3(\rho^{7/2})
 \quad\text{in }L^\infty(\Om).
\end{equation}
\end{lemma}
\begin{proof}
On $\partial\Om$ the difference $V-a\delta^{3/2}H(\cdot,\xi)$ is
$O_3(\rho^{7/2})$ in every fixed spatial $C^m$ norm by expansion of
the explicit formula, since the center stays a positive distance
from the boundary. Inside $\Om$, $E$ is the harmonic extension of
$V|_{\partial\Om}$. The extension operator is linear and independent
of $q$. Boundary Schauder estimates, applied with smooth boundary
data to each parameter derivative, give the same remainder in
$C^4(\overline\Om)$ before composition. The chain rule proves
\eqref{eq:transportH} and the interior part of
\eqref{eq:transportE}.

Outside $B_r(\xi_0)$ the explicit formula gives, for $i=0,1$,
\[
 |D_x^i\partial_q^\alpha\widetilde V(x)|
 \le L\rho^{3/2}(1+|x|)^{-3-i}.
\]
Indeed the transformed distance to $\xi$ is bounded below there, and
the map is the identity at infinity. On $\Om^c$ we have $\widetilde
E=\widetilde V$. The interior and exterior traces of each parameter
derivative agree since $T_q$ fixes a neighborhood of $\partial\Om$
and $W$ has zero trace for every $q$. Gluing the two $H^1$ estimates
proves \eqref{eq:transportE}. Finally \eqref{eq:fixedcore} and
scaling give \eqref{eq:transportV}.
\end{proof}

\begin{lemma}\label{lem:fractionalC3}
For the whole-space seminorm of the zero extension,
\begin{align}
 [W]_s^2&=B\delta^{2-2s}+O_3(\rho^{5/2-s}),
 \label{eq:fracC3}\\
 \|W\|_2^2&=C\delta^2+O_3(\rho^3).
 \label{eq:massC3}
\end{align}
\end{lemma}
\begin{proof}
We use the difference quotient representation \cite{DPV}. For
related changes of variables in fractional energies see \cite{DFW}.
With $\Delta_{xy}f=f(x)-f(y)$, define
\[
 \mathcal K_q(x,y)=\frac{j_q(x)j_q(y)}
 {|T_q(x)-T_q(y)|^{5+2s}},\qquad
 \mathcal B_{s,q}(f,g)=\frac{c_{5,s}}2
 \iint_{\R^5\times\R^5}\Delta_{xy}f\,\Delta_{xy}g\,
 \mathcal K_q(x,y)\,dx\,dy .
\]
Thus $\mathcal B_s(f,g)=\mathcal B_{s,q}(\widetilde f,\widetilde
g)$. All parameter derivatives of $T_q(x)-T_q(y)$ of positive order
are $O(|x-y|)$. The lower Lipschitz bound and the chain rule give
\[
 |\partial_q^\alpha\mathcal K_q(x,y)|
 \le L|x-y|^{-5-2s}\quad(x\ne y,\ |\alpha|\le3).
\]
For fixed $f,g\in H^1(\R^5)$, Cauchy--Schwarz yields an integrable
majorant and $|(\partial_q^\alpha\mathcal B_{s,q})(f,g)|\le
L[f]_s[g]_s$. The same estimate one order higher for the kernel
justifies the product rule in bilinear operator norm.

By Fourier interpolation and Lemma~\ref{lem:transport},
\[
 [\partial_q^\alpha\widetilde V]_s\le L\rho^{1-s},
 \qquad [\partial_q^\alpha\widetilde E]_s\le L\rho^{3/2}
 \quad (|\alpha|\le3).
\]
Subtracting the exact whole-space value $[V]_s^2=B\delta^{2-2s}$
leaves
\[
 -2\mathcal B_{s,q}(\widetilde V,\widetilde E)
 +\mathcal B_{s,q}(\widetilde E,\widetilde E)
 =O_3(\rho^{5/2-s})+O_3(\rho^3).
\]
This proves \eqref{eq:fracC3}. For the mass, the mixed term on
$B_r(\xi_0)$ is $O_3(\rho^3)$ because $\int_{B_r(\xi_0)}
V_0\,dx=O(\rho^{3/2})$ by radial integration and $\widetilde
E=O_3(\rho^{3/2})$ there. On the complement both factors are
$O_3(\rho^{3/2})$ in $L^2$. The Jacobian has bounded derivatives, so
expansion of $\|V-E\|_2^2$ proves \eqref{eq:massC3}.
\end{proof}

\begin{proof}[Proof of Theorem~\ref{thm:trialC3}]
We first claim
\begin{equation}\label{eq:robinC3}
 I(q):=\int_\Om V^{p-1}E\,dx
 =AR(\xi)\delta^3+O_3(\rho^5).
\end{equation}
After the change of variables, the part outside $B_r(\xi_0)$ is
$O_3(\rho^5)$ by the tail estimates. In the ball use
\eqref{eq:transportH}. The error contributes
$O_3(\rho^{7/2}\rho^{3/2})$ by \eqref{eq:fixedcore}. On each sphere
centered at $\xi_0$ in this ball the average of $H(T_q(x),\xi)$
equals $R(\xi)$ by harmonicity, since $T_q$ is a similarity there.
The remaining weight $\widetilde V^{p-1}j_q$ is radial and its
integral over the ball is $a\delta^{3/2}+O_3(\rho^{7/2})$ by
subtracting the exterior tail. This identity holds for every nearby
$q$, proving \eqref{eq:robinC3} with its derivatives.

The projection identity gives $\|\nabla W\|_2^2=\int_\Om
V^p\,dx-I(q)$, where $\int_\Om V^p\,dx=K+O_3(\rho^5)$. We next
verify
\[
 \int_\Om W^p\,dx=K-pI(q)+O_3(\rho^5).
\]
Shrink $r$ if needed so that $0\le z=\widetilde E/\widetilde V
\le1/2$ on $B_r(\xi_0)$ for sufficiently small $\rho$. Indeed, $z\le
L(\rho^2+|x-\xi_0|^2)^{3/2}$ there. By \eqref{eq:fixedcore} each
derivative of $z$ through order three is bounded by
$L\rho^{3/2}/V_0$. Write $(1-z)^p-1+pz=z^2 b(z)$ with $b$ smooth on
$[0,1/2]$. The differentiated Taylor remainder, including the
Jacobian, is therefore bounded by $L\rho^3 V_0^{p-2}$. Its integral
is $O(\rho^5)$ since $\int_{B_r(\xi_0)}V_0^{4/3}\,dx=O(\rho^2)$. Off
this ball $\widetilde W/\rho^{3/2}$ and its first three parameter
derivatives are bounded. Since $v\mapsto(v^+)^p$ is $C^3$ for
$p=10/3$, this region also contributes $O_3(\rho^5)$.

Combining the local terms gives $K/5+AR(\xi)\delta^3/2+
O_3(\rho^5)$. The fractional and mass errors in the energy are
$O_3(\rho^{7/2+s})$ and $O_3(\rho^4)$, respectively, by
Lemma~\ref{lem:fractionalC3}. Division by $\rho^3$ proves
\eqref{eq:trialC3}.
\end{proof}

\begin{proposition}\label{prop:residualC2}
For $\phi\in X$ set $\mathcal
R_\rho(q)[\phi]=J'_{\eps,\rho\Lambda}(W) [\phi\circ T_q^{-1}]$. On
each of the above coordinate neighborhoods,
\[
 \max_{|\alpha|\le2}\|\partial_q^\alpha\mathcal R_\rho(q)\|_{X^*}
 \le L\rho^2 .
\]
\end{proposition}
\begin{proof}
The projection equation expresses the local nonlinear residual as
the pairing of $(\widetilde V^{p-1}-\widetilde W^{p-1})j_q$ with
$\phi$. On the inner ball, factor $1-(1-z)^{p-1}$ as $z$ times a
smooth function. The preceding bounds give a majorant
$L\rho^{3/2}V_0^{4/3}$ through two derivatives. Its $L^{10/7}$ norm
is $O(\rho^3)$ by scaling. On the rest of $\Om$ the corresponding
bound is $O(\rho^{7/2})$ since $v\mapsto(v^+)^{7/3}$ is $C^2$.
Sobolev's inequality bounds the pairing. The mass term is
$O_2(\rho^2)\|\phi\|_X$ by
\eqref{eq:transportE}--\eqref{eq:transportV} and Poincar\'e's
inequality. The fractional term $\eps\mathcal B_{s,q}(\widetilde
W,\phi)$ is bounded through two derivatives by
$L\eps\rho^{1-s}[\phi]_s \le L\rho^{2+s}\|\phi\|_X$. Summing proves
the assertion.
\end{proof}

The residual estimate uses transported test functions.
Section~\ref{sec:reduction} solves the normal equation and estimates
the resulting change in energy through three derivatives.

\section{Lyapunov--Schmidt Reduction
and Uniform Differentiability} \label{sec:reduction}

We use the coordinates of Section~4 for uniform parameter estimates
and the original coordinates to test criticality. This distinction
avoids differentiating translations of arbitrary $H^1$ functions.
All bounds are uniform on fixed compact subsets of the parameter
region $t>0$, $\xi\in\Om$, $\Lambda>0$, for fixed $0<s<1$.

Let $(\cdot,\cdot)_X$ be the Dirichlet inner product. Write
$D_0=\delta\partial_\delta$, $D_i=\delta\partial_{\xi_i}$ for $1\le
i\le5$, and set
\[
 Z_i=D_iW=P D_iV,\qquad
 M_q=\operatorname{span}\{Z_0,\ldots,Z_5\},\qquad
 Y_q=M_q^{\perp_X}.
\]
Here $q=(t,\xi,\Lambda)$, $\delta=\rho t$ and $\eps=\rho^{1+2s}$.
The derivatives $D_i$ act on the profile only. We abbreviate
$J=J_{\eps,\rho\Lambda}$ and use $L$ for uniform positive constants.

\begin{lemma}\label{lem:normal5}
The restriction $L_q=J''(W)|_{Y_q\times Y_q}:Y_q\to Y_q^*$ is
invertible for small $\rho$, with $\|L_q^{-1}\|\le L$.
\end{lemma}
\begin{proof}
We adapt the contradiction argument for critical reductions in
\cite[Proposition~3.2]{Pis}. The whole-space modes are
$\psi_0=-3U/2-y\cdot\nabla U$ and $\psi_i=-\partial_i U$. For
$(\mathcal S_q v)(y)=\delta^{3/2}v(\xi+\delta y)$, $\mathcal
S_q(D_iV)=\psi_i$. Moreover, $\mathcal S_q Z_i\to\psi_i$ strongly in
$\dot H^1(\R^5)$. Indeed the rescaled projection is the Dirichlet
projection onto $H_0^1((\Om-\xi)/\delta)$ with zero extension. Its
error on any fixed profile tends to zero by approximation with
compactly supported smooth functions. The same argument applies to
$W$ and $U$. Thus the Gram matrices $\mathsf{M}_q=((Z_i,Z_j)_X)$
converge to a positive definite matrix. Also $\|D_j Z_i\|_X\le L$ by
contraction of $P$ and scaling of the second derivatives.

The whole-space linearized equation for $\psi_i$ implies
$\|J''(W)[Z_i,\cdot]\|_{X^*}=o(1)$. Indeed the rescaled potential
$(\mathcal S_q W)^{p-2}$ converges to $U^{p-2}$ in $L^{5/2}$, and
the fractional and mass forms have operator norms $O(\eps+\rho)$ on
$X$. If the inverse bound fails, take $\rho_n\downarrow0$ and
$v_n\in Y_{q_n}$ with $\|v_n\|_X=1$ and $L_{q_n}v_n\to0$ in the
respective dual norms. Symmetry, the mode estimates and the bounded
inverse Gram matrices give $J''(W_n)[v_n,\cdot]\to0$ on all of $X$.

A subsequence of $\mathcal S_{q_n}v_n$ converges weakly in $\dot
H^1$ to $v$. Testing with rescaled compactly supported functions
yields
\[
 -\Delta v=(p-1)U^{p-2}v,\qquad
 \int_{\R^5}\nabla v\cdot\nabla\psi_i=0\quad(0\le i\le5).
\]
The nondegeneracy theorem of Pistoia and Vaira \cite[Theorem~1.1,
Laplacian case]{PV} gives $v=0$. Local $L^2$ compactness and the
small $L^{5/2}$ tail of $U^{p-2}$ then imply $\int_\Om
W_n^{p-2}v_n^2\to0$ by H\"older's inequality. Testing with $v_n$
gives $1=o(1)$, a contradiction. The lower bound gives closed range,
and self-adjointness after Riesz identification gives surjectivity.
This argument allows negative eigenvalues on $Y_q$.
\end{proof}

We detail the differentiability estimates since $p=10/3<4$. Let
$T_q,j_q$ be as in Section~4, and use a tilde for composition with
$T_q$. The transported Dirichlet product is
\[
 d_q(f,g)=\int_\Om j_q
 (DT_q^{-T}\nabla f)\cdot(DT_q^{-T}\nabla g)\,dx .
\]
It is uniformly equivalent to the Dirichlet product. Denote the
transported energy by $\mathcal E(q,f)=J(f\circ T_q^{-1})$. Its
quadratic part uses $d_q$, $\eps\mathcal B_{s,q}$ and the mass form
with density $j_q$. These forms have bounded derivatives through
order three in operator norm by the kernel estimate of Section~4,
which treats the two variables simultaneously as in \cite{DFW}. The
remaining term is $-\int_\Om j_q(f^+)^p/p$.

The functions $\widetilde Z_i$ are uniformly $C^3$ in $q$ with
values in $X$. On the inner ball the unprojected modes composed with
$T_q$ are $(t/t_0)^{-3/2}$ times the corresponding fixed modes at
$(t_0,\xi_0)$. Away from the ball their spatial gradients and
values, including three parameter derivatives, are $O(\rho^{3/2})$.
Their harmonic corrections satisfy the same bound on $\Om$ by smooth
boundary extension, as in Lemma~\ref{lem:transport}. Thus the
$d_q$-orthogonal projection $\Pi_q$ onto the transported normal
space $\widetilde Y_q$ has uniformly bounded derivatives through
order three by the Gram formula
\[
 \Pi_q f=f-\sum_{i,j=0}^5\widetilde Z_i(\mathsf{M}_q^{-1})_{ij}
 d_q(\widetilde Z_j,f).
\]
On a small fixed neighborhood of $q_0$ put $Y=\widetilde Y_{q_0}$
and $A_q=\Pi_q|_Y$. This is a uniformly bounded isomorphism onto
$\widetilde Y_q$ with bounded inverse. Indeed
$\Pi_q\Pi_{q_0}+(I-\Pi_q)(I-\Pi_{q_0})$ is close to the identity and
intertwines the two projections. The neighborhood can be chosen
independently of $\rho$.

Set $a_q=\widetilde W$ and
\[
 \mathcal H(q,y)=\mathcal E(q,a_q+A_qy),\qquad
 \ell(q)=\mathcal H_y(q,0),\qquad
 N(q,y)=\mathcal H(q,y)-\mathcal H(q,0)-\ell(q)[y].
\]
The map $\mathcal H$ is jointly $C^3$ with uniformly bounded
derivatives on bounded sets of $Y$. For $j\le3$ the derivatives of
$(v^+)^p$ are bounded by $L|v|^{p-j}$, so the assertion follows from
H\"older's inequality and $X\hookrightarrow L^p$.

\begin{lemma}\label{lem:jets5}
For $\|y\|_X\le1$, the following operator norm estimates hold.
\begin{align}
 \|\ell\|_{C^3(Y^*)}&\le L\rho^2,\label{eq:ell5}\\
 \|\partial_q^k N(q,y)\|&\le L\|y\|_X^2\qquad(0\le k\le3),
 \label{eq:N5}\\
 \|\partial_q^k N_y(q,y)\|&\le L\|y\|_X\qquad(0\le k\le2).
 \label{eq:Ny5}
\end{align}
Here $q$ derivatives keep $y$ fixed.
\end{lemma}
\begin{proof}
For \eqref{eq:ell5}, we extend Proposition~\ref{prop:residualC2} by
one derivative only along the projected family. On the inner ball
$D=B_r(\xi_0)$, $a_q=\widetilde V(1-z)$, where $0\le z\le1/2$ and
the derivatives of $z$ through order three are bounded by
$L\rho^{3/2}/V_0$. Thus the differentiated difference $\widetilde
V^{p-1}-a_q^{p-1}$ is bounded by $L\rho^{3/2}V_0^{4/3}$ through
order three, of $L^{10/7}$ norm $O(\rho^3)$.

For the exterior estimate we need a bound relative to $a_q$ near the
boundary. In physical coordinates,
\[
 W(x)\ge c\rho^{3/2}\operatorname{dist}(x,\partial\Om)
 \quad(x\in\Om).
\]
Indeed $W(x)=\int_\Om G(x,z')V(z')^{p-1}\,dz'$. For poles $z'$ in a
fixed interior compact neighborhood of the centers, $G(x,z')\ge
c\operatorname{dist}(x,\partial\Om)$ by positivity, the boundary
point lemma \cite[Chapter~3]{GT}, compactness and the positive
singularity on the diagonal. Integrating over $B_\delta(\xi)$ proves
the bound. Outside $D$ the derivatives of $a_q$ through order three
are $O(\rho^{3/2})$ in spatial $C^1$, by the explicit tail and
harmonic extension. They vanish on the boundary, where $T_q$ is
fixed. Together with the inner estimates this gives
\begin{equation}\label{eq:relative5}
 |\partial_q^\alpha a_q|\le L a_q\quad (1\le|\alpha|\le3)
 \quad\text{in }\Om .
\end{equation}
Consequently the exterior derivatives of $a_q^{p-1}$ are
$O(\rho^{7/2})$ even at order three. These bounds justify
differentiation in $L^{10/7}$ by dominated convergence for fixed
$\rho$. The same order estimate for $\widetilde V^{p-1}$ outside $D$
follows directly. The mass and fractional bounds in
Proposition~\ref{prop:residualC2} hold through order three by
Lemma~\ref{lem:transport} and the kernel bounds. Composition with
$A_q$ proves \eqref{eq:ell5}.

For clarity, write $f(v)=(v^+)^p/p$ and $b=A_qy$. The nonlinear part
of $N$ uses $f(a+b)-f(a)-f'(a)b$ with $a=a_q>0$. For $0\le j\le3$
the scalar inequality
\[
 a^j|f^{(j)}(a+b)-f^{(j)}(a)-f^{(j+1)}(a)b|
 \le L(a+|b|)^{p-2}|b|^2
\]
follows by Taylor expansion for $|b|\le a/2$, and by homogeneity and
$a\le2|b|$ otherwise. Higher derivatives at $a$ here are ordinary
derivatives on the positive half-line. Likewise, for $0\le j\le2$,
\[
 a^j|f^{(j+1)}(a+b)-f^{(j+1)}(a)|
 \le L(a+|b|)^{p-2}|b|.
\]
For $j=0,1$ one also has $a^j|f^{(j+2)}(a+b)|\le L(a+|b|)^{p-2}$.
Define $B_y=\sum_{|\alpha|\le3}|\partial_q^\alpha(A_qy)|$, so
$\|B_y\|_p\le L\|y\|_X$. In the chain rule, terms with zero, one or
two differentiated $b$ factors satisfy the three bounds above using
\eqref{eq:relative5}. Three such factors give at most
$L(a+B_y)^{p-3}B_y^3$. Altogether a majorant for the differentiated
remainder is $L(a+B_y)^{p-2}B_y^2$. For one $y$ variation $h$ and at
most two $q$ derivatives the corresponding majorant is
$L(a+B_y)^{p-2}B_y B_h$, by the last two scalar bounds and
$|f'''(a+b)|\le L(a+|b|)^{p-3}$. H\"older's inequality proves
\eqref{eq:N5}--\eqref{eq:Ny5}. The bounded Jacobian derivatives and
the quadratic forms preserve these estimates.
\end{proof}

\begin{theorem}\label{thm:reduce5}
For small $\rho$ there is a unique uniformly small $\phi_q\in Y_q$
satisfying
\[
 J'(W+\phi_q)[v]=0\quad(v\in Y_q).
\]
In each transported chart $\|\widetilde\phi_q\|_{C^2_q(X)} \le
L\rho^2$. The reduced energy $\mathcal J_\rho(q)=J(W+\phi_q)$
satisfies
\begin{align}
 \|\mathcal J_\rho-J(W)\|_{C^3_q}&\le L\rho^4,\label{eq:energy5}\\
 \rho^{-3}(\mathcal J_\rho-K/5)&=F_\Lambda+O_3(\rho^{\gamma_s}).
 \label{eq:corrected5}
\end{align}
For fixed $\Lambda$, its critical points in $(t,\xi)$ yield positive
weak solutions. Conversely every solution admitting this
decomposition with small normal component arises in this way.
\end{theorem}

\begin{proof}
\emph{Solving the normal equation.} Put $G=\mathcal H_y$. The
operator $B_q=G_y(q,0)$ is the pullback of $L_q$ by
$y\mapsto(A_qy)\circ T_q^{-1}$, so it has a uniformly bounded
inverse by Lemma~\ref{lem:normal5}. As in the contraction step of
\cite[Section~3]{Pis}, consider $y-B_q^{-1}G(q,y)$. Its derivative
in $y$ is bounded by $L\|y\|_X$ since $\mathcal H$ has bounded third
derivative. On a fixed small ball this bound is at most $1/2$, and
the image of zero has norm $O(\rho^2)$ by \eqref{eq:ell5}. Thus
there is a unique small zero $y(q)$ of $G$ with $\|y(q)\|_X\le
L\rho^2$. The inverse of $G_y(q,y(q))$ remains uniformly bounded.
Uniqueness identifies the physical corrections on overlapping
charts.

The implicit function theorem gives $y\in C^2$. Equations
\eqref{eq:ell5} and \eqref{eq:Ny5} imply $\|G_q\|+\|G_{qq}\|\le
L\rho^2$ at the solution, with subscripts here denoting partial
derivatives. Differentiating $G(q,y(q))=0$ once gives $\|Dy\|\le
L\rho^2$. Along any unit parameter direction the second derivative
satisfies
\[
 G_y y''=-G_{qq}-2G_{qy}y'-G_{yy}[y',y'] .
\]
Bounded third derivatives of $\mathcal H$ now give $\|D^2y\|\le
L\rho^2$. Since $\widetilde\phi_q=A_qy(q)$, the claimed transported
estimate follows.

\emph{Three derivatives of the critical value.} Stationarity gives
$D\mathcal J_\rho=\mathcal H_q(q,y(q))$, hence $\mathcal J_\rho\in
C^3$. Write $D(\mathcal J_\rho-J(W))=\ell_q[y]+N_q(q,y)$, evaluating
$y=y(q)$. Along a unit direction its two further derivatives are
\begin{align*}
 &\ell_{qq}[y]+\ell_q[y']+N_{qq}+N_{qy}[y'],\\
 &\ell_{qqq}[y]+2\ell_{qq}[y']+\ell_q[y'']
 +N_{qqq}+2N_{qqy}[y']+N_{qyy}[y',y']+N_{qy}[y''] .
\end{align*}
All terms are $O(\rho^4)$ by Lemma~\ref{lem:jets5}, the estimates on
$y$ and boundedness of $N_{qyy}$. The value estimate follows from
$\ell[y]+N(q,y)$. Polarization gives \eqref{eq:energy5} for mixed
derivatives. Theorem~\ref{thm:trialC3} gives \eqref{eq:corrected5}.
The third derivative of the correction never enters this formula. In
particular, all estimates use only the $C^3$ regularity of the
energy and the separate bounds on $\ell$ and $N$ in
Lemma~\ref{lem:jets5}.

\emph{Criticality in physical coordinates.} For each fixed $\rho>0$
the physical Gram projections depend smoothly on $(t,\xi)$. Using
these projections to identify nearby normal spaces, the implicit
function theorem gives a physical $C^2$ correction since the normal
Hessian at $W+\phi_q$ differs from $L_q$ by $O(\rho^2)$ in operator
norm. Uniqueness identifies it with the correction just constructed.
We need no uniform bound on its unscaled physical derivatives.

The Riesz representative of $J'(W+\phi_q)$ belongs to $M_q$. Writing
it as $\sum_i c_i Z_i$ and differentiating $(Z_i,\phi_q)_X=0$ gives
\[
 D_j\mathcal J_\rho
 =\sum_{i=0}^5 c_i\big((Z_i,Z_j)_X-(D_j Z_i,\phi_q)_X\big).
\]
Here $D_0=t\partial_t$ and $D_j=\rho t\partial_{\xi_j}$ for $j>0$,
at fixed $\Lambda$. The matrix is $\mathsf{M}_q+O(\rho^2)$, hence
invertible. Thus criticality is equivalent to $c_i=0$ for all $i$.

\emph{Positivity.} Set $u=W+\phi_q$. It is nonzero since
$\|W\|_X^2\to K>0$. Testing with its negative part gives $u\ge0$ for
small $\rho$ since $\rho\Lambda<\lambda_1(\eps)$. We give a
logarithmic test argument for strict positivity, related to the weak
Harnack method in \cite{GK}. For $0\le\eta\in C_c^\infty(\Om)$ and
$h>0$, test the supersolution inequality with $\eta^2/(u+h)\in X$.
For $a,b>0$ the identity
\[
 (a-b)(c^2/a-d^2/b)=(c-d)^2-
 (\sqrt{b/a}\,c-\sqrt{a/b}\,d)^2
\]
bounds the nonlocal term above by $\eps[\eta]_s^2$. Expanding the
local term and using Young's inequality gives
\[
 \int_\Om\eta^2|\nabla\log(u+h)|^2
 \le4\|\nabla\eta\|_2^2+2\eps[\eta]_s^2 .
\]
If a ball compactly contained in $\Om$ met both $\{u=0\}$ and
$\{u>0\}$ in positive measure, choose $\eta=1$ there. Poincar\'e's
inequality for $\log(1+u/h)$, which vanishes on a fixed subset of
positive measure, would give a uniform $L^2$ bound on that ball,
contrary to Fatou's lemma as $h\downarrow0$. Connectedness and
overlapping balls give $u>0$ almost everywhere.
\end{proof}
To ensure that distinct critical points of the reduced energy give
rise to distinct solutions of the original problem, we establish the
injectivity of the parametrization of the corrected profiles.
\begin{lemma}\label{lem:injective5}
On the fixed compact parameter set, at each fixed $\Lambda$,
distinct pairs $(t,\xi)$ give distinct corrected profiles for all
sufficiently small $\rho$.
\end{lemma}
\begin{proof}
Otherwise two profiles agree along a sequence $\rho\downarrow0$.
Their whole-space bubbles differ by $o(1)$ in Dirichlet norm by the
projection estimate and the correction bound. Rescaling at the first
bubble gives $t'/t\to1$ and $(\xi'-\xi)/\delta\to0$. Indeed the
scale ratios are bounded above and below, unbounded relative
translations give weak limit zero, and equal limiting bubbles have
identical centers and scales. Put
$h=((\delta'-\delta)/\delta,(\xi'-\xi)/\delta)$. Uniform second
derivative bounds in these scaled variables give $W'-W=\sum_i
h_iZ_i+O_X(|h|^2)$ and $\|Z'_i-Z_i\|_X\le L|h|$. Pairing
$W'-W=\phi_q-\phi_{q'}$ with each $Z_i$ and using the two
orthogonality conditions yields $|\mathsf{M}_qh|\le
L(|h|^2+\rho^2|h|)$. Uniform invertibility forces $h=0$, a
contradiction.
\end{proof}

\section{Saddle-Node Bifurcation
and Separation of Thresholds} \label{sec:bifurcation}

We first fix one nondegenerate global minimum $\xi_*$ of $R$. Write
$K=S^{5/2}$, $\rho=\eps^{1/(1+2s)}$, $\gamma_s=\min\{1,1/2+s\}$ and
$\lambda=\rho\Lambda$. The parameter $\Lambda$ will vary on a fixed
interval containing both limiting thresholds. The count below refers
to the normal decompositions of Section~5 with centers near $\xi_*$.

\begin{proof}[Proof of Proposition~\ref{prop:introfold}]
Set $a=AR_*/C$ and $b=B/C$. At $\xi_*$ the two scalar functions are
\[
 h(t)=at+bt^{-2s},\qquad
 g(t)=h(t)+\tfrac t2h'(t)=\tfrac32at+(1-s)bt^{-2s}.
\]
Both are strictly convex and diverge at either endpoint of
$(0,\infty)$. Their respective minimizers satisfy
\[
 t_{\rm var}=(2sb/a)^{1/(1+2s)},\qquad
 t_0=\left(\frac{2(1-s)}{3}\right)^{1/(1+2s)}t_{\rm var}
 <t_{\rm var}.
\]
The minimum of $ut+vt^{-2s}$ for $u,v>0$ equals
$(1+2s)(u/(2s))^{2s/(1+2s)}v^{1/(1+2s)}$. Hence
\begin{equation}\label{eq:limitratio6}
 \frac{\Lambda_{\rm fold}}{\Lambda_{\rm var}}
 =\frac{g(t_0)}{h(t_{\rm var})}
 =\big((3/2)^{2s}(1-s)\big)^{1/(1+2s)}<1 ,
\end{equation}
since $\log(1-s)<-s$ and $2\log(3/2)<1$. The scale derivative of
$F_\Lambda$ is $Ct(g(t)-\Lambda)$ at $\xi_*$. At a root the scale
Hessian is $Ctg'(t)$, the mixed block vanishes and the spatial block
is $At^3D^2R(\xi_*)/2>0$. This gives the root count and the reduced
indices. Finally,
\begin{equation}\label{eq:criticalvalue6}
 F_{g(t)}(t,\xi_*)=-\tfrac C4 t^3h'(t).
\end{equation}
Thus the stationary energy correction is positive for $t<t_{\rm
var}$ and negative for $t>t_{\rm var}$. Its zero lies on the
increasing part of $g$, since $g(t_{\rm var})=\Lambda_{\rm var}$.
\end{proof}

\begin{proposition}\label{prop:graph6}
There are a compact interval $I=[l,r]\subset(0,\infty)$ with
$l<t_0<t_{\rm var}<r$, a ball $D$ about $\xi_*$ and $\eta>0$ such
that the following holds for small $\rho$. In the window
\[
 \Lambda_{\rm fold}-\eta\le\Lambda\le\Lambda_{\rm var}+\eta
\]
all reduced critical points in $I\times D$ are given by
\[
 \xi=\xi_\rho(t,\Lambda),\qquad \Lambda=g_\rho(t),
 \qquad \xi_\rho=\xi_*+O_{C^2}(\rho^{\gamma_s}),\quad
 g_\rho=g+O_{C^2(I)}(\rho^{\gamma_s}).
\]
The graph has a unique minimum at $t_\rho$. Writing
$\Lambda_\rho^f=g_\rho(t_\rho)$, the number of distinct solutions in
this class is zero, one or two according as
$\Lambda<\Lambda_\rho^f$, $\Lambda=\Lambda_\rho^f$ or
$\Lambda>\Lambda_\rho^f$ within the window.
\end{proposition}

\begin{proof}
Choose $\eta>0$ with $2\eta<\Lambda_{\rm fold}$ and choose $l,r$ so
that both endpoint values of $g$ exceed $\Lambda_{\rm var}+2\eta$.
Take a compact interval $J\subset(0,\infty)$ containing the window
and $g(I)$ in its interior. Put
\[
 H_\rho(t,\xi,\Lambda)=\rho^{-3}
 \big(\mathcal J_\rho(t,\xi,\Lambda)-K/5\big).
\]
By Theorem~\ref{thm:reduce5}, $H_\rho=F_\Lambda+
O_{C^3}(\rho^{\gamma_s})$ on $I\times\overline D\times J$. Choose
$D$ sufficiently small that $D^2R$ is uniformly positive there. The
spatial Hessian of $H_\rho$ is then uniformly positive. The implicit
function theorem at $\xi_*$, compactness of $I\times J$ and strict
convexity in $\xi$ give a unique spatial critical point
$\xi_\rho(t,\Lambda)$ in $D$. The bound on its displacement follows
from the uniform inverse bound and the gradient estimate at $\xi_*$.
Differentiating the spatial equation twice yields the stated $C^2$
estimate, since the limiting solution is constant and $R$ is smooth
near $\xi_*$.

Eliminate the spatial variables and define
\[
 e_\rho(t,\Lambda)=H_\rho(t,\xi_\rho(t,\Lambda),\Lambda),
 \qquad d_\rho(t,\Lambda)=\frac{\partial_t e_\rho(t,\Lambda)}{Ct}.
\]
Spatial stationarity gives $\partial_t e_\rho=\partial_t H_\rho$ at
the selected center. Consequently
\begin{equation}\label{eq:scalar6}
 d_\rho=g(t)-\Lambda+O_{C^2}(\rho^{\gamma_s}),\qquad
 \partial_\Lambda e_\rho=-Ct^2/2+O(\rho^{\gamma_s}).
\end{equation}
For each $t\in I$, $d_\rho$ has opposite signs at the endpoints of
$J$ and $\partial_\Lambda d_\rho<-1/2$. Its unique zero
$\Lambda=g_\rho(t)$ has the asserted $C^2$ estimate by implicit
differentiation. Since $\min_I g''>0$, $g_\rho$ is strictly convex
and $g_\rho'$ changes sign. The endpoint margins give the count on
the entire window. Theorem~\ref{thm:reduce5} and
Lemma~\ref{lem:injective5} identify the critical points with
distinct positive weak solutions in the specified class.
\end{proof}

\begin{proof}[Proof of Theorem~\ref{prop:introtransfer}]
Proposition~\ref{prop:graph6} gives $t_\rho=t_0+O(\rho^{\gamma_s})$
and $\Lambda_\rho^f=\Lambda_{\rm fold}+O(\rho^{\gamma_s})$. At the
minimum, $d_\rho=\partial_t d_\rho=0$ and
\[
 \partial_\Lambda d_\rho<0,\qquad
 \partial_{tt}d_\rho=-\partial_\Lambda d_\rho\,g_\rho''(t_\rho)>0 .
\]
These are the scalar turning point conditions after elimination of
the normal and spatial variables. For the general local
parametrization principle see \cite[Theorem~3.2]{CR73}. Here the
curve in the original space is regular as well. At $t_\rho$ the
parameter derivative $g_\rho'$ vanishes, whereas the tangent in
$(t,\xi)$ has first component one. Its image cannot vanish, since
the matrix pairing the scaled profile derivatives with the six modes
in Theorem~\ref{thm:reduce5} is invertible. Thus $\lambda_{\rm
fold}(\eps)=\rho\Lambda_\rho^f$ is a nondegenerate local fold. By
Theorem~\ref{thm:threshold} and \eqref{eq:limitratio6},
\begin{equation}\label{eq:gap6}
 \lambda_{\rm var}(\eps)-\lambda_{\rm fold}(\eps)
 =\rho(\Lambda_{\rm var}-\Lambda_{\rm fold})+O(\rho^{3/2})>0 .
\end{equation}
\end{proof}

For $\Lambda_\rho^f<\Lambda\le\Lambda_{\rm var}+\eta$ let $t_-<t_+$
denote the two roots of $g_\rho(t)=\Lambda$. Write $u_\pm$ for the
corresponding solutions and
$E_\pm=J_{\eps,\rho\Lambda}(u_\pm)=K/5+\rho^3e_\rho(t_\pm,\Lambda)$.

\begin{proposition}\label{prop:energies6}
Both energies decrease strictly in $\Lambda$ and $E_->E_+$. The
smaller scale has $E_->K/5$ throughout the interval. There is
exactly one $\Lambda_\rho^c$ at which $E_+=K/5$, with
\[
 \Lambda_\rho^c=\Lambda_{\rm var}+O(\rho^{\gamma_s}),\qquad
 \rho\Lambda_\rho^c\ge\lambda_{\rm var}(\eps).
\]
For fixed small $\rho$ and $\mu=\Lambda-\Lambda_\rho^f\downarrow0$,
put $\kappa_\rho=g_\rho''(t_\rho)$ and $b_\rho=-\partial_\Lambda
d_\rho(t_\rho,\Lambda_\rho^f)$. Then
\begin{align}
 t_\pm&=t_\rho\pm\sqrt{2\mu/\kappa_\rho}+o(\sqrt\mu),
 \label{eq:opening6}\\
 E_--E_+&=\rho^3\left(
 \frac43 Ct_\rho b_\rho\sqrt{2/\kappa_\rho}\,\mu^{3/2}
 +o(\mu^{3/2})\right).
 \label{eq:barrier6}
\end{align}
\end{proposition}

\begin{proof}
Criticality and the chain rule give
$dE_\pm/d\Lambda=-\rho\|u_\pm\|_2^2/2<0$ away from the fold. Between
the roots $g_\rho(t)<\Lambda$, so $d_\rho(t,\Lambda)<0$ and
\[
 E_--E_+=-\rho^3\int_{t_-}^{t_+}Ct\,d_\rho(t,\Lambda)\,dt>0 .
\]
At $\Lambda_{\rm var}+\eta$ the limiting smaller root is below $t_0$
and the larger one exceeds $t_{\rm var}$. Equation
\eqref{eq:criticalvalue6} gives opposite signs for their limiting
corrections, while at the fold the common limiting correction is
positive. This proves existence and uniqueness of the crossing. At
$\Lambda_{\rm var}$ the larger root is $t_{\rm
var}+O(\rho^{\gamma_s})$ since $g'(t_{\rm var})>0$. The normalized
energy there is $O(\rho^{\gamma_s})$, and its derivative along the
branch is bounded away from zero by \eqref{eq:scalar6}. This proves
the rate.

At the crossing, testing the equation with $u=u_+$ gives
$\|u\|_p^p=5E_+=K$. Consequently $S\|u\|_p^2=K$ and
$Q_\eps(u)=\rho\Lambda_\rho^c$ by the equation. Taking the infimum
gives the claimed inequality.

Finally Taylor expansion of $g_\rho$ at $t_\rho$ gives
\eqref{eq:opening6}. For $t=t_\rho+\sqrt\mu\,z$ with bounded $z$,
the mean value theorem in $\Lambda$ gives
\[
 d_\rho(t,\Lambda)=b_\rho\mu(\kappa_\rho z^2/2-1)+o(\mu)
\]
uniformly in $z$. Substitution in the integral for the difference of
energies proves \eqref{eq:barrier6}.
\end{proof}

\begin{theorem}\label{thm:firstcross6}
Suppose every global minimum of $R$ is nondegenerate. List them as
$\xi_1,\ldots,\xi_m$ and denote the corresponding crossings by
$\Lambda_{\rho,j}^c$. Then, for small $\eps$,
\begin{equation}\label{eq:exact6}
 \lambda_{\rm var}(\eps)=\rho\min_{1\le j\le m}\Lambda_{\rho,j}^c
 =\rho\Lambda_{\rm var}+O(\rho^{1+\gamma_s}).
\end{equation}
In particular, with a unique nondegenerate global minimum the larger
scale crosses the Sobolev energy exactly at $\lambda_{\rm
var}(\eps)$.
\end{theorem}
\begin{proof}
The minimum set is compact since $R$ diverges at the boundary.
Nondegeneracy makes each minimum isolated, hence the set is finite.
Use disjoint center balls and common parameter intervals in
Proposition~\ref{prop:graph6}. By Proposition~\ref{prop:energies6}
it suffices to show that an endpoint minimizer belongs to one of the
larger-scale branches.

By Proposition~\ref{prop:endpoint} choose a nonnegative minimizer
$v$ with $\|v\|_p=\|U\|_p$. The Euler equation of the quotient has
nonlinear coefficient $S\|v\|_p^{2-p}=1$, so $v$ solves the equation
at $\lambda_{\rm var}(\eps)$ with energy $K/5$. By
Theorem~\ref{thm:threshold} and Lemma~\ref{lem:projection},
$\|v-PU_{\delta,\xi}\|_X=o(1)$ with $\delta/\rho\to t_{\rm var}$ and
$\operatorname{dist}(\xi,\{\xi_1,\ldots,\xi_m\})\to0$.

We now impose the six orthogonality conditions of Section~5. For
$z=(z_0,z')$ near zero put $W_z=PU_{\delta(1+z_0),\xi+\delta z'}$
and $B_i(z)=(v-W_z,\partial_{z_i}W_z)_X$, $0\le i\le5$. Then
$B(0)=o(1)$ and $DB(0)=-\mathsf M_q+o(1)$, where $\mathsf M_q$ is
the uniformly invertible Gram matrix of Lemma~\ref{lem:normal5}. The
derivatives of $W_z$ through order three are uniformly bounded in
$X$ by scaling and contraction of $P$. Thus $DB$ is uniformly
Lipschitz on a fixed small ball. The map $z\mapsto z-DB(0)^{-1}B(z)$
is a contraction there after shrinking the ball, with displacement
$o(1)$ at zero. Its fixed point satisfies $z=o(1)$. At this point
the six derivatives span the new mode space and $v-W_z$ is normal.

Uniqueness of the small correction in Theorem~\ref{thm:reduce5} now
places $v$ on one of the curves of Proposition~\ref{prop:graph6}.
Its adjusted scale still tends to $t_{\rm var}>t_0$, so it lies on
the larger-scale branch. Its energy forces the corresponding
crossing to occur at $\lambda_{\rm var}(\eps)/\rho$. This proves
\eqref{eq:exact6}.
\end{proof}

For a selected nondegenerate global minimum, both constructed
solutions have energy strictly above $K/5$ whenever $\lambda_{\rm
fold}(\eps)<\lambda<\lambda_{\rm var}(\eps)$. No conclusion about
absence of other solutions below the fold follows from this local
description.

\section{Multiplicity, Nondegeneracy
and Morse Index of Bifurcating Solutions} \label{sec:morse}

We compute the Morse index in the full energy space $X=H_0^1(\Om)$,
with the Dirichlet inner product. The index of the scale and center
variables alone misses one negative direction associated with
changes in amplitude.

For a positive solution $u$ and fixed $\lambda=\rho\Lambda$ let
\begin{equation}\label{eq:hessian7}
 B_u(v,w)=a_\eps(v,w)-\lambda\int_\Om vw\,dx
 -(p-1)\int_\Om u^{p-2}vw\,dx,\qquad
 (L_uv,w)_X=B_u(v,w).
\end{equation}
Write $m(u)$ for the maximal dimension of a subspace on which $B_u$
is negative definite and $\nu(u)=\dim\ker L_u$. The self-adjoint
operator $L_u$ is the identity plus a compact operator. Indeed, the
mass and fractional terms are compact by the embeddings of
Section~2. Approximation of $u^{p-2}$ in $L^{5/2}$ by bounded
functions gives compactness of the potential term by H\"older's
inequality and the compact embedding into $L^2$. In particular,
$m(u)$ is finite and $\nu(u)=0$ means that the weak linearized
equation has only the zero solution.

\begin{theorem}\label{thm:index7}
Let $\xi_*$ be a nondegenerate global minimum of $R$. For all
sufficiently small $\rho$, in the window of
Proposition~\ref{prop:graph6}, the smaller and larger scale
solutions above the fold satisfy, respectively,
\begin{equation}\label{eq:indices7}
 (m(u_-),\nu(u_-))=(2,0),\qquad
 (m(u_+),\nu(u_+))=(1,0).
\end{equation}
At the fold the solution $u_f$ satisfies $(m(u_f),\nu(u_f))=(1,1)$.
Its kernel is spanned by the tangent to the solution curve
parametrized by the scale $t$.
\end{theorem}

\begin{lemma}\label{lem:normal7}
For $u=W+\phi_q$ on the corrected family, the restriction of
$J''_{\eps,\rho\Lambda}(u)$ to $Y_q$ has a uniformly bounded inverse
and exactly one negative direction for small $\rho$.
\end{lemma}
\begin{proof}
On the corrected family we use $(u^+)^{p-2}$ in the Hessian when the
profile has no prescribed sign. By Theorem~\ref{thm:reduce5},
$\|\phi_q\|_X=O(\rho^2)$. The change of the Hessian from $W$ to $u$
has operator norm $O(\rho^2)$ by the bounded third derivative of the
energy on bounded sets. Lemma~\ref{lem:normal5} and the inverse
perturbation estimate give a uniform spectral gap about zero on
$Y_q$.

To count negative directions, let $V=U_{\delta,\xi}$ and set
\[
 B_V^0(v,v)=\|\nabla v\|_2^2-(p-1)\int_{\R^5}V^{p-2}v^2\,dx .
\]
The sharp Sobolev inequality and its equality case \cite{Talenti}
give $\D(V)=0$ and $\D\ge0$. For $\int_{\R^5}V^{p-1}v\,dx=0$
differentiation yields
\[
 B_V^0(v,v)=\tfrac12\D''(V)[v,v]\ge0 ,
\]
since $S\|V\|_p^{2-p}=1$. Thus this form is nonnegative on a
hyperplane. By the projection estimate and the correction bound,
$\|u-V\|_p=o(1)$, uniformly in the parameter set. Hence
\[
 \|(u^+)^{p-2}-V^{p-2}\|_{5/2}=o(1),\qquad
 \big|J''_{\eps,\rho\Lambda}(u)[v,v]-B_V^0(v,v)\big|
 \le o(1)\|v\|_X^2\quad(v\in X).
\]
If the negative spectral space of the restriction had dimension at
least two, it would contain a unit vector in the above hyperplane.
The uniform spectral gap would give a value at most $-c<0$,
contradicting the last estimate.

For the reverse bound, project $W$ orthogonally onto $Y_q$ and call
the result $v_q$. Since $(V,D_iV)_{\dot H^1}=0$ by scale and
translation invariance, the mode convergence and Gram bounds of
Lemma~\ref{lem:normal5} give $(W,Z_i)_X=o(1)$ and $\|v_q-V\|_{\dot
H^1}=o(1)$. Consequently
\[
 J''_{\eps,\rho\Lambda}(u)[v_q,v_q]=(2-p)K+o(1)<0 .
\]
This proves the assertion. The nondegeneracy of the whole-space
bubble enters through the inverse estimate in Section~5 \cite{PV}.
\end{proof}

\begin{proof}[Proof of Theorem~\ref{thm:index7}]
Write $z=(t,\xi)$ and $\Psi(z,\Lambda)=W+\phi_q$ in physical
coordinates. At a reduced critical point set $T=D_z\Psi(\R^6)$. The
invertible matrix of pairings with the six modes in
Theorem~\ref{thm:reduce5} gives $X=Y_q\oplus T$. For $v\in Y_q$
choose a smooth local section $v(z')\in Y_{q'}$ through $v$ by the
physical Gram projection at fixed $\Lambda$. Differentiate
$J'_{\eps,\rho\Lambda}(\Psi(z',\Lambda))[v(z')]=0$ at $z$. Since
$J'_{\eps,\rho\Lambda}(u)=0$, the term involving the derivative of
the section vanishes. It follows that
\[
 B_u(D_z\Psi\,h,v)=0,\qquad
 B_u(D_z\Psi\,h,D_z\Psi\,k)=D_z^2\mathcal J_\rho[h,k].
\]
This is an exact splitting of the quadratic form. By
Lemma~\ref{lem:normal7}, the full index equals one plus the negative
index of $D_z^2H_\rho$, and its nullity equals that of
$D_z^2H_\rho$, where $H_\rho=\rho^{-3}(\mathcal J_\rho-K/5)$.

At $\xi=\xi_\rho(t,\Lambda)$ the spatial block
$P_\rho=\partial_{\xi\xi}H_\rho$ is positive definite. Completing
the square in the spatial variables leaves the scalar
\[
 \partial_{tt}H_\rho-\partial_{t\xi}H_\rho P_\rho^{-1}
 \partial_{\xi t}H_\rho=\partial_{tt}e_\rho.
\]
The equality follows by differentiating the spatial criticality
equation. Along $\Lambda=g_\rho(t)$,
\begin{equation}\label{eq:sign7}
 \partial_{tt}e_\rho=Ct\,\partial_t d_\rho
 =-Ct\,\partial_\Lambda d_\rho\,g_\rho'(t).
\end{equation}
By \eqref{eq:scalar6} the coefficient of $g_\rho'$ is positive.
Strict convexity gives the signs $-,0,+$ on the smaller scale, at
the fold and on the larger scale. This proves the index and nullity
formulas even arbitrarily close to the fold.

Put $\mathcal U(t)=\Psi(t,\xi_\rho(t,g_\rho(t)),g_\rho(t))$. At
$t=t_\rho$ the parameter derivative $g_\rho'$ vanishes, so $\mathcal
U'(t_\rho)=D_z\Psi(1,\partial_t\xi_\rho)\ne0$. Differentiating the
weak equation there gives $L_{u_f}\mathcal U'(t_\rho)=0$, which
identifies the kernel.
\end{proof}

\begin{proposition}\label{prop:cross7}
For fixed small $\rho$ the simple eigenvalue $\sigma(t)$ of
$L_{\mathcal U(t)}$ issuing from zero satisfies
\begin{equation}\label{eq:slope7}
 \sigma'(t_\rho)=
 \frac{\rho^3 C t_\rho b_\rho\kappa_\rho}
 {\|\mathcal U'(t_\rho)\|_X^2}>0,\qquad
 b_\rho=-\partial_\Lambda d_\rho(t_\rho,\Lambda_\rho^f),\quad
 \kappa_\rho=g_\rho''(t_\rho).
\end{equation}
Here the eigenvalue is taken in the Dirichlet inner product.
\end{proposition}
\begin{proof}
This is the simple eigenvalue crossing at a turning point studied in
\cite[Theorem~3.6]{CR73}. We compute the coefficient directly. Let
$L(t)=L_{\mathcal U(t)}$ with $\lambda=\rho g_\rho(t)$ and
$w=\mathcal U'(t_\rho)$. The family is $C^1$ in operator norm. The
implicit function theorem applied to $(L(t)v-\sigma
v,(\|v\|_X^2-1)/2)$ at $(t_\rho,w/\|w\|_X,0)$ gives a local $C^1$
eigenpair, since $L(t_\rho)$ is invertible on $w^\perp$.
Differentiation gives $\sigma'(t_\rho)\|w\|_X^2=(L'(t_\rho)w,w)_X$.

Let $v(t)$ be the partial derivative in $t$ of
$\Psi(t,\xi_\rho(t,\Lambda),\Lambda)$ with $\Lambda$ held fixed,
evaluated afterwards at $\Lambda=g_\rho(t)$. Then $v(t_\rho)=w$. By
criticality and \eqref{eq:sign7},
\[
 (L(t)v(t),v(t))_X
 =\rho^3\partial_{tt}e_\rho(t,g_\rho(t))
 =-\rho^3Ct\,\partial_\Lambda d_\rho(t,g_\rho(t))g_\rho'(t).
\]
At $t_\rho$ the two terms containing $v'$ vanish since
$L(t_\rho)w=0$. Differentiation proves \eqref{eq:slope7}.
\end{proof}

\begin{theorem}\label{thm:multiple7}
Suppose $R$ has $m$ distinct nondegenerate global minima
$\xi_1,\ldots,\xi_m$. Denote their fold values by $\lambda_{{\rm
fold},j}(\eps)$. For all sufficiently small $\eps$, the interval
\[
 \max_{1\le j\le m}\lambda_{{\rm fold},j}(\eps)
 <\lambda<\lambda_{\rm var}(\eps)
\]
is nonempty. At each such $\lambda$ there are at least $2m$ distinct
nondegenerate positive weak solutions with energy above $K/5$. Of
the constructed solutions, $m$ have index one and $m$ have index
two.
\end{theorem}
\begin{proof}
Choose disjoint center balls and a common window as in
Proposition~\ref{prop:graph6}. Each fold divided by $\rho$ converges
to $\Lambda_{\rm fold}<\Lambda_{\rm var}$, so the interval is
nonempty by Theorem~\ref{thm:threshold}. Both scales exist at each
center throughout it. Lemma~\ref{lem:injective5} applied to the
finite union of compact parameter sets separates the profiles.
Theorem~\ref{thm:index7} gives their indices. Finally a positive
solution with energy at most $K/5$ would satisfy
$\|u\|_p^p=5J_{\eps,\lambda}(u)\le K$ and therefore
\[
 Q_\eps(u)-\lambda=
 \frac{\|u\|_p^p-S\|u\|_p^2}{\|u\|_2^2}\le0,
\]
contrary to the definition of $\lambda_{\rm var}(\eps)$. The count
does not exclude additional solutions outside the chosen
neighborhoods.
\end{proof}

\section*{Data Availability Statement}

Data sharing is not applicable to this article, as no datasets were
generated or analyzed during the current study.

\section*{Conflict of Interest}

The author declares that there are no conflicts of interest related
to this work.

\section*{Declaration of AI Use}

During the preparation of this manuscript, the author used ChatGPT 
(OpenAI) to improve the clarity, grammar, and phrasing of the text,
as well as to assist with reference formatting and the verification
of bibliographic information, including Digital Object Identifiers
(DOIs). The author assumes full responsibility for the accuracy,
originality, mathematical validity, and scientific content of the
manuscript.

\section*{Funding}

The author received no financial support for the research,
authorship, or publication of this article.

\noindent \textsc{$^{1}$ Khaled Khachnaoui}\\
$^{1}$ University of Kairouan, Preparatory Institute for Engineering
Studies \\Department of
 Mathematics\\Tunisia,\\
\texttt{k{\_}khachnaoui@yahoo.com} \\
\noindent \mbox{} \\

\end{document}